\documentclass[11pt,a4paper]{article}
\usepackage[T1]{fontenc}
\usepackage{lmodern,amsmath,amssymb,amsthm,microtype}
\usepackage{tikz,booktabs}
\usetikzlibrary{arrows.meta}
\usepackage[margin=2.7cm]{geometry}
\usepackage[hidelinks]{hyperref}
\newtheorem{theorem}{Theorem}
\newtheorem{lemma}[theorem]{Lemma}
\newcommand{\PP}{\mathbb{P}}
\title{Fibonacci Solitaire and the Arcsine Law}
\author{Alexander Gnedin}
\date{}
\begin{document}
\maketitle

\begin{abstract}
\noindent
Fibonacci Solitaire is a simple game of chance which arranges a deck of $2n$ cards in couples and singletons. We show, by looking at the lowest card, that the times when the matching is perfect 
 are distributed like zeros of the simple random walk. In particular, the last such time has the discrete arcsine distribution.
A bijection translates this as a property of the number of elements in even cycles of a random permutation.
The number of times of perfect match is shown to have the same distribution as the number of highest cards which are all matched with lower cards.
By a recent result of Tang, the arcsine distribution appears as the time spent above zero by the walk driven by ascents and descents of a random permutation; we connect this result with the solitaire, and construct
a bijection of permutations which takes the time above zero to the last time of perfect match. An essential step is a version of Sparre Andersen's rearrangement which acts on permutations, and preserves the number of descents and the last element. A further bijection takes the whole set of ladder times of a random walk, associated with a random permutation, to the set of times of perfect match.
\end{abstract}

\section{Introduction}

\begin{figure}[ht]
\centering
\begin{tikzpicture}[x=1.15cm,y=0.8cm,font=\small]
\begin{scope}
\draw[gray!40,step=1] (0,0) grid (8,2);
\draw[->] (0,0)--(8.5,0); \draw[->] (0,0)--(0,2.6) node[right] {cards on the table};
\foreach \y in {0,1,2} \node[left] at (0,\y) {$\y$};
\draw[very thick] (0,0)--(1,1)--(2,2)--(3,1)--(4,0)--(5,1)--(6,0)--(7,1)--(8,2);
\foreach \x/\y in {1/1,2/2,3/1,5/1,7/1,8/2} \fill (\x,\y) circle (2pt);
\foreach \x in {0,4,6} \filldraw[fill=white,thick] (\x,0) circle (2.6pt);
\node[left] at (0.25,-0.65) {new card};
\foreach \x/\v in {1/6,2/2,3/4,4/8,5/3,6/7,7/5,8/1} \node at (\x,-0.65) {$\v$};
\node[left] at (0.25,-1.25) {table};
\foreach \x/\v in {1/6,2/{2\,6},3/6,4/\varnothing,5/3,6/\varnothing,7/5,8/{1\,5}} \node at (\x,-1.25) {$\v$};
\end{scope}
\begin{scope}[yshift=-3.1cm]
\draw[gray!40,step=1] (0,-1) grid (8,1);
\draw[->] (0,0)--(8.5,0); \draw[->] (0,-1)--(0,1.6) node[right] {up-down walk};
\foreach \y in {-1,0,1} \node[left] at (0,\y) {$\y$};
\draw[very thick] (0,0)--(1,-1)--(2,0)--(3,1)--(4,0)--(5,1)--(6,0)--(7,-1);
\foreach \x/\y in {0/0,1/-1,2/0,3/1,4/0,5/1,6/0,7/-1} \fill (\x,\y) circle (2pt);
\end{scope}
\end{tikzpicture}
\caption{The deck $6\,2\,4\,8\,3\,7\,5\,1$. Above: the game, with circles at the times when the table is empty. Below: the walk $S_i$ in the first seven steps, which are determined by the eight cards.}

\label{fig}
\end{figure}
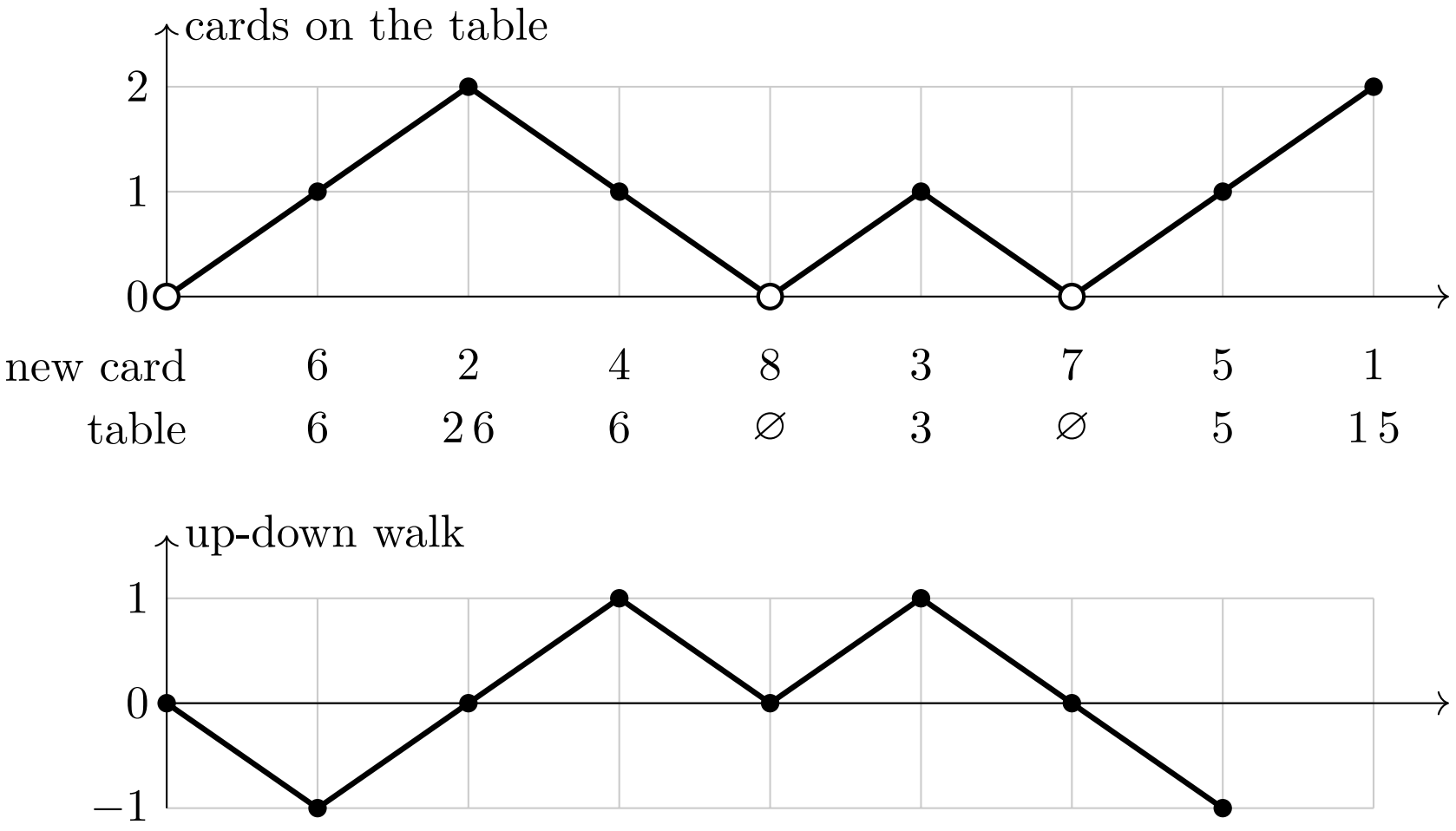

To play Fibonacci Solitaire, a deck of cards with values $1,2,\dots,2n$ is shuffled and the cards are dealt face up on the table one at a time. If the new card is higher than the lowest card on the table,
the cards are coupled and removed. Otherwise, in particular when the table is empty, the new card is added to those on the table.
The game is won if the table is empty after all $2n$ cards are dealt, that is the matching is perfect with no singletons left over.
For instance, if the deck is in the order $6\,2\,4\,8\,3\,7\,5\,1$, the player sees on the table
\[
6,\quad 2\,6,\quad 6,\quad \varnothing,\quad 3,\quad \varnothing,\quad 5,\quad 1\,5,
\]
where $\varnothing$ means that the table is empty, see Figure~\ref{fig}.

The game was introduced in \cite{GK00} and studied in \cite{GK02}, in particular, it was shown that the probability of winning is
\[
u_n=\binom{2n}{n}\frac1{2^{2n}},
\]
best known as the return probability for the simple random walk. The coincidence goes further.

\begin{theorem}\label{thm:zeros}
The set of times when the table is empty has the same distribution as the set of zeros of the simple random walk with $2n$ steps.
Thus, the probability that $2k$ is the last time when the player sees an empty table equals
\begin{equation}\label{arc}
u_k\,u_{n-k},\qquad k=0,\dots,n.
\end{equation}
\end{theorem}

The distribution (\ref{arc}) is the classic discrete arcsine law. The fact was observed in \cite{GK00} as a property of a
growth process on the Young--Fibonacci graph. The proof given below only uses permutations. 
In \cite{GK02} it was also shown that the number of cards left on the table at the end of the game (singletons) has the same distribution as the number of odd cycles of a random permutation. It turns out that even
cycles have a meaning in the game as well. The game makes sense for a deck of any size $m$, although it is never won for odd $m$. In the next theorem we include odd decks, because in the proof the cards will be deleted one or two at a time. We write $[m]$ for the set $\{1,\dots,m\}$.

\begin{theorem}\label{thm:cyc}
For every $m$ there is a bijection of the set of permutations of $[m]$
onto itself, which takes the last time the table is empty to the number of elements in even cycles, and the number of cards left on the
table to the number of odd cycles. In particular, for $m=2n$ the number of elements in even cycles of a random permutation has distribution {\rm(\ref{arc})}.
\end{theorem}

The solitaire has a hidden symmetry between the order in which the cards are dealt and the order of their values. To give an example, let $Z$ be the number of times when the table is empty, not counting the beginning of the game. In a couple we call the lower card \emph{bottom} and the higher card \emph{top}.
Let $K$ be the biggest $k$ such that the $k$ highest cards in the deck are all tops. For the deck in Figure~\ref{fig} the couples are $2\,4$, $6\,8$ and $3\,7$. The cards $8$ and $7$ are tops and $6$ is not, therefore $K=2$, and also $Z=2$. In general $K$ and $Z$ are different: for the deck $1\,2\,3\,4\,5\,6$ the couples are $1\,2$, $3\,4$ and $5\,6$, hence $K=1$ while $Z=3$.

The couples and the singletons, which result from the game, are called blocks. We order them by their lowest cards, which are the bottoms of the couples and the singletons themselves. Let $v$ be the word in which the $j$th letter is $2$ if the $j$th block is a couple, and $1$ if it is a singleton. For the deck in Figure~\ref{fig} the blocks are $1$, $2\,4$, $3\,7$, $5$, $6\,8$, so $v=1\,2\,2\,1\,2$.

\begin{theorem}\label{thm:high}
For the deck of $2n$ cards, $K$ and $Z$ have the same distribution
\begin{equation}\label{returns}
\PP[K=k]=\PP[Z=k]=\binom{2n-k}{n}\frac{1}{2^{2n-k}}\,,\qquad k=0,\dots,n.
\end{equation}
Moreover, conditionally on $v$ the variables $K$ and $Z$ are independent and identically distributed.
\end{theorem}

The words $v$ are called Fibonacci words, since the number of such words with the sum of letters $m$ is a Fibonacci number, hence the name of the game.
By Theorem~\ref{thm:zeros} the distribution of $Z$ is that of the number of returns to zero of the simple random walk, for which (\ref{returns}) is a classic formula \cite[Section III.6]{FellerI}.
In Section~\ref{sec:high} we construct a bijection of permutations which exchanges $K$ and $Z$.

The arcsine law also governs another permutation statistic. Let $a_1,\dots,a_{2n}$ be the values of cards in the shuffled deck.
Consider a walk which starts at $S_0=0$, moves up, $S_i=S_{i-1}+1$, if $a_i<a_{i+1}$, and moves down, $S_i=S_{i-1}-1$, if $a_i>a_{i+1}$. Let
\[
N_n=\#\{k\le n: S_{2k-1}>0\}.
\]
At odd times the walk is not at zero, so it does not change sign between the times $2k-2$ and $2k$. Therefore $2N_n$ is the time the walk spends above zero within $2n$ steps. (The last step, from $S_{2n-1}$ to $S_{2n}$, is
determined by one more card $a_{2n+1}$, but $N_n$ does not depend on it.)

\begin{theorem}\label{thm:tang}
$\PP[N_n=k]=u_k\,u_{n-k}$ for $k=0,\dots,n$.
\end{theorem}

The walk was first studied in \cite{OV}. In \cite{Fang} it was shown that the limit distribution of $N_n/n$ is the continuous arcsine law, that is beta distribution with parameters $(1/2,1/2)$, and the theorem was conjectured. The theorem was proved by Tang \cite{Tang}, who observed that the signs of the walk at odd times are the same as for a certain random walk with independent symmetric increments, and
applied the arcsine law for such walks, see \cite[Section XII.8]{Feller}. In Section~\ref{sec:walk} we recall this connection and Darling's proof \cite{Darling} of the arcsine law, where a key identity is supplied by the Fibonacci Solitaire.

It should be stressed that the last time the table is empty and $2N_n$ are different functions of the permutation. For the deck in Figure~\ref{fig} the last time the table is empty is $6$, while the walk spends time $2N_4=4$ above zero.
Nevertheless, the two can be matched.

\begin{theorem}\label{thm:bij}
There is an explicit bijection of the set of permutations of $[2n]$ onto itself, which takes $2N_n$ to the last time the table is empty.
\end{theorem}

The bijection is constructed in Section~\ref{sec:bij}. Together with Theorem~\ref{thm:zeros} it gives a bijective proof of Theorem~\ref{thm:tang}. One step in the construction relies on \cite{BDN}.

Two further results are of independent interest. The first step of the construction takes $N_n$ to the position of the maximum of another random walk, which Tang \cite{Tang} associated with a random permutation, see Section~\ref{sec:walk}. By Theorem~\ref{thm:phi} it preserves the number of descents and the last card, so the two variables have the same distribution also jointly with these characteristics of the permutation.
Theorem~\ref{thm:all} provides a bijection which takes the whole set of ladder times of this random walk, and not only the last of them, to the set of times when the table is empty.

\section{The lowest card}\label{sec:low}

To prove Theorem~\ref{thm:zeros} we adapt the argument used in \cite[Section 5]{GK02} to count the cards left on the table. Cards leave the table in couples, so the table is never empty after an odd number of cards.
We consider the card with value $1$. If it is not the last in the deck, it is added to the table, and then coupled with the next card and removed. The couple
leaves the table as it was, hence both cards can be deleted from the deck without affecting the rest of the game. If $1$ is the last card, it stays on the table, and we delete it together with the card before it. In both cases we call the other deleted card the \emph{ally} of $1$. So the ally of $1$ is its mate, that is the top of the couple, unless $1$ is the last card.

We repeat this with the lowest of the remaining cards, and so on. When $2j$ cards are left, let $c_j\in\{1,\dots,2j\}$ be the place of the lowest card, and let $e_j\in\{1,\dots,2j-1\}$ be the rank of its ally among the other cards. The deck is recovered from the digits $c_1,e_1,\dots,c_n,e_n$ by returning the cards in the reverse order,
and every sequence of digits is possible. In this construction $c_j$ tells us where to insert the new minimum in the permutation, and $e_j$ tells us where to insert its ally in the inverse permutation. This is a relative of Laisant's factorial code of a permutation \cite{Laisant}, better known as the Lehmer code. The common feature is that the digits can be chosen independently of one another. Hence for a random deck they are independent random variables, and each of them is uniformly distributed on its range.

For instance, from the deck $6\,2\,4\,8\,3\,7\,5\,1$ we delete $1$ with its ally $5$, then the couples $2\,4$, $3\,7$ and $6\,8$. The digits $(c_4,e_4),\dots,(c_1,e_1)$ are $(8,4),(2,2),(3,2),(1,1)$.

Let $L_j$ be the last time the table is empty in the game with the $2j$ cards which are left at this stage. We have $L_0=0$ and
\begin{equation}\label{L}
L_j=\begin{cases} L_{j-1}+2,& \text{if~~} c_j\le L_{j-1}+1,\\ L_{j-1},& \text{if~~} c_j> L_{j-1}+1.\end{cases}
\end{equation}
Indeed, for $c_j<2j$ the lowest card and its ally are inserted after $c_j-1$ cards. If $c_j-1\le L_{j-1}$, the last time increases by two, otherwise the couple appears when the table is not empty any more. For $c_j=2j$ the lowest card is left on the table, and the last time does not change.

The game with $2n$ cards is won if $L_n=2n$, which means that $L_j$ increases in every step. By (\ref{L}) this occurs if and only if $c_j\ne 2j$ for all $j$. Similarly, the table is never empty after the first card is dealt if and only if $c_j\ne1$ for all $j$. Since the digits are independent and uniform, both events have the same probability
\[
\prod_{j=1}^n\Big(1-\frac1{2j}\Big)=u_n .
\]

Now, whenever the table is empty the game starts anew with a smaller deck. What happens until time $2k$ depends on the relative ranking of the first $2k$ cards, and if the table
is empty at that time, what happens later depends on the relative ranking of the remaining cards. The two rankings are independent. It follows that for
$0<k_1<\dots<k_j\le n$ the table is empty at times $2k_1,\dots,2k_j$ with probability $u_{k_1}u_{k_2-k_1}\cdots u_{k_j-k_{j-1}}$. This is also the probability that the simple random walk is at zero at these times.
Since such probabilities determine the distribution of a random set, the first claim of the theorem follows. By the same argument, the last time the table is empty is $2k$ with probability $u_ku_{n-k}$,
and Theorem~\ref{thm:zeros} is proved. 

The last claim can be also seen from (\ref{L}). As the deck grows by inserting new lowest cards with their allies, $L_j$ increases by two with probability $(2i+1)/(2j)$, given $L_{j-1}=2i$. This is the rule of the Markov--P\'olya urn with initial weights $\frac12,\frac12$, for which the distribution is well known. Note that the last zero of the random walk does not follow this rule as the number of steps grows, though for each fixed number of steps the distribution is the same.

Summing over the values of the last time we obtain the well-known identity
\begin{equation}\label{conv}
\sum_{k=0}^n u_k\,u_{n-k}=1,\qquad n=0,1,\dots
\end{equation}

To illustrate, the $6!=720$ orders of a deck of six cards are distributed as follows according to the set of times when the table is empty:
\begin{center}
\begin{tabular}{@{}lcccccccc@{}}
\toprule
empty at times & never & $2$ & $4$ & $2,4$ & $6$ & $2,6$ & $4,6$ & $2,4,6$\\
\midrule
orders of the deck, of $720$ & 225 & 135 & 45 & 90 & 45 & 45 & 45 & 90\\
random walk paths, of $64$ & 20 & 12 & 4 & 8 & 4 & 4 & 4 & 8\\
\bottomrule
\end{tabular}
\end{center}
The proportions in two rows are the same. The last time is $0,2,4,6$ for $225,135,135,225$ orders, respectively, and these are also the numbers of orders with $N_3=0,1,2,3$.

\section{Even and odd cycles}

The bijection in Theorem~\ref{thm:cyc} is defined by induction on the number of cards $m$, which may be even or odd. We write the deck as a sequence, and the corresponding permutation $\sigma$ by its cycles. When some cards are deleted, only the ranks of the remaining cards matter, so the shorter deck is again a permutation of the same kind. We do not relabel the cards, and write $1$ for the lowest of them. For the empty deck there is nothing to do.

We delete from the deck the card $1$ if it is the last, and otherwise delete $1$ together with the next card $f$, which is its mate. Let $\sigma'$ be the permutation which corresponds to the shorter deck by the induction hypothesis. It acts on the set of remaining cards. We define the permutation $\sigma$ for the whole deck as follows.

\emph{Case 1: the card $1$ is the last.} Then $\sigma$ has the cycles of $\sigma'$, and $1$ is a fixed point, that is one more odd cycle. In the game, $1$ is added to the table and stays there. Hence there is one more card left on the table, and the last time the table is empty does not change.

\emph{Case 2: the card $1$ is followed by $f$.} Let $i$ be the number of cards dealt before $1$. If $i=0$, then $\sigma$ has the cycles of $\sigma'$ and one more cycle $(1\,f)$. If $i>0$, we list the elements of $\sigma'$, first those in even cycles and then those in odd cycles, each group in increasing order. Let $a$ be the $i$th element of the list. We insert $1$ and $f$ in the cycle of $a$ immediately before $a$, so that $(\cdots\,b\,a\,\cdots)$ becomes $(\cdots\,b\,1\,f\,a\,\cdots)$.
The length of the cycle increases by two, hence the number of odd cycles does not change. In the game, the couple $1\,f$ is removed as soon as $f$ is dealt, hence the number of cards left on the table does not change either.

It remains to compare the last times in Case 2. Let $2k$ be the last time the table is empty in the game with the shorter deck. With the couple $1\,f$ inserted after $i$ cards, the last time becomes $2k+2$ if $i\le 2k$, and remains $2k$ if $i>2k$. By the induction hypothesis $2k$ is also the number of elements in even cycles of $\sigma'$. So for $i>0$ the element $a$ belongs to an even cycle precisely when $i\le 2k$, while for $i=0$ the new cycle is even. Therefore the number of elements in even cycles changes in the same way.

Conversely, let $\sigma$ be given by its cycles. If $1$ is a fixed point, then $1$ was the last card of the deck, and we delete this cycle. Otherwise let $f$ be the element which follows $1$ in its cycle. Then $1$ was followed by $f$ in the deck, and we delete $1$ and $f$ from the cycle. If nothing remains of the cycle, then $i=0$. Otherwise let $a$ be the element which followed $f$ in the cycle. Then $i$ is the place of $a$ in the list for the remaining permutation $\sigma'$. By induction $\sigma'$ determines the shorter deck, and we return $1\,f$ to it after the first $i$ cards. This completes the proof of Theorem~\ref{thm:cyc}.

In our running example we delete $1$, then the couples $2\,4$, $3\,7$ and the card $5$, and there remains the couple $6\,8$. Going back, we obtain
\[
(6\,8),\quad (6\,8)(5),\quad (3\,7\,8\,6)(5),\quad (2\,4\,3\,7\,8\,6)(5),\quad (2\,4\,3\,7\,8\,6)(5)(1).
\]
There are $6$ elements in even cycles and two odd cycles, in agreement with Figure~\ref{fig}.

The games won correspond to permutations with even cycles only, and the games where the table is never empty after the first card is dealt correspond to permutations with odd cycles only. The equality of probabilities translates as the known fact that
among permutations of $2n$ elements the two sets have the same cardinality, see \cite{BMW,Chen} for bijections between them. In terms of the solitaire game a bijection is very simple. The next lemma is immediate from Section~\ref{sec:low}.

\begin{lemma}\label{lem:won}
Replacing every digit $c_j=1$ by $c_j=2j$ is a bijection between the decks for which the game is won and the decks for which the table is never empty after the first card is dealt.
\end{lemma}

For example, the game is won for the deck $1\,4\,3\,2\,6\,5$ with $c_3,c_2,c_1$ equal to $1,2,1$. The new digits are $6,2,2$, with the same allies. Returning the cards we obtain
\[
5\,3,\qquad 5\,2\,6\,3,\qquad 5\,2\,6\,3\,4\,1,
\]
and in the game with the last deck the player sees $5$, $2\,5$, $5$, $3\,5$, $5$, $1\,5$. In other words, a couple which was in front of the deck when it was deleted goes to the end in the reversed order.

\section{High cards and empty tables}\label{sec:high}

In this section the deck has any size $m$, and the cards are deleted one or two at a time as in the previous section. Let $v$ be the word defined before Theorem~\ref{thm:high}, for the deck of size $m$.

We consider the lowest card of the deck. If it is a singleton, it is the last card. Deleting it changes neither $K$ nor $Z$. Otherwise, it is immediately followed by its mate, and we delete both. Let $d-1$ be the number of other cards, and let $K'$ and $Z'$ be the values of $K$ and $Z$ for the deck of these cards. The deck is recovered by choosing one of $d$ places for the couple and one of $d$ ranks for the mate.

We list the $d$ places in the following order: first the places where the table is empty, including the beginning of the game, in the order of time, and then the other places, also in the order of time. Let $z\in[d]$ be the index of the chosen place in this list. Let $x\in[d]$ be the rank of the mate among the $d$ cards without the lowest one, counted from the highest. So $x=1$ if the mate is the highest card.

The couple creates a new time when the table is empty if and only if it is inserted at a time when the table is empty. There are $Z'+1$ such places, so $Z=Z'+1$ if $z\le Z'+1$, and $Z=Z'$ otherwise.
The mate is a top, and the other cards do not change their roles. Hence the run of $K'$ highest tops becomes longer if and only if at most $K'$ of the other cards are higher than the mate. So $K=K'+1$ if $x\le K'+1$, and $K=K'$ otherwise.

We see that the two rules are the same. Therefore, if we exchange $z$ and $x$ in every step and return the cards, we obtain a deck with the values of $K$ and $Z$ exchanged. Singletons are returned as they were, hence $v$ is the same. This defines a bijection of the set of permutations of $[m]$ onto itself, which preserves $v$ and exchanges $K$ with $Z$. Applied twice it gives the initial deck.

For example, let the deck be $1\,2\,3\,4\,5\,6$, with $K=1$ and $Z=3$. Returning the cards we obtain
\begin{center}
\begin{tabular}{@{}clcclc@{}}
\toprule
$(z,x)$ & deck & $K,Z$ & exchanged & deck & $K,Z$\\
\midrule
$(1,1)$ & $5\,6$ & $1,1$ & $(1,1)$ & $3\,4$ & $1,1$\\
$(1,3)$ & $3\,4\,5\,6$ & $1,2$ & $(3,1)$ & $3\,2\,5\,4$ & $2,1$\\
$(1,5)$ & $1\,2\,3\,4\,5\,6$ & $1,3$ & $(5,1)$ & $3\,2\,5\,1\,6\,4$ & $3,1$\\
\bottomrule
\end{tabular}
\end{center}
On the left, each couple is put in front of the deck, and its mate is the lowest possible. On the right, each mate is the highest card, and the couple is put in the last place where the table is not empty. For instance, for the deck $3\,2\,5\,4$ the table is empty at the beginning and after $4$ cards, so the list of places, given by the number of cards dealt before the couple, is $0,4,1,2,3$, and the index $z=5$ means the place after $3$ cards. For the deck $3\,2\,5\,1\,6\,4$ the couples are $2\,5$, $1\,6$ and $3\,4$, so the three highest cards are tops, and the table is empty only at the end.

If the deck is random and $v$ is given, all numbers $z$ and $x$ are independent, and each of them is uniformly distributed on $[d]$, where $d$ is determined by $v$. Since $Z$ depends only on the numbers $z$, and $K$ depends in the same way on the numbers $x$, conditionally on $v$ they are independent and identically distributed. For $m=2n$ this proves Theorem~\ref{thm:high}. For $m=2n+1$ the distribution (\ref{returns}) is the same, because the last card of an odd deck has no effect on $Z$.

In particular, $K=0$ means that the highest card is a singleton. This has the same probability $u_n$ as the event that the table is never empty after the first card is dealt.

\section{The up-down walk}\label{sec:walk}

We may replace the values of cards by independent random variables $U_1,U_2,\dots$ with uniform distribution on $[0,1]$: this does not affect the game nor the walk $S_i$. Set $U_0=0$.

It is convenient to view $U_0,U_1,\dots$ as the positions of a particle which jumps on a circle of unit length, always in the positive direction. 
Let $V_j$ be the length of the jump from $U_{j-1}$ to $U_j$, that is
$V_j=U_j-U_{j-1}$ in the case of ascent, and $V_j=U_j-U_{j-1}+1$ in the case of descent. Given $U_0,\dots,U_{j-1}$, the position $U_j$ is uniformly distributed on the circle, hence so is the length $V_j$ of the jump, whatever the value of $U_{j-1}$. Therefore $V_1,V_2,\dots$ are independent and uniform on $[0,1]$. The particle passes through $0$ precisely when there is a descent, so in the first $2i$ jumps it covers
the distance $d_i+U_{2i}$, where $d_i$ is the number of descents in $U_0,U_1,\dots,U_{2i}$. This is a familiar way to see that the integer part of the sum of independent uniform variables is distributed like the number of descents in a random permutation, see \cite[Section I.9]{Feller} and \cite[Section 7.3]{GO2}. Now let
\begin{equation}\label{T}
T_i=\sum_{j=1}^{i}(1-V_{2j-1}-V_{2j})=i-d_i-U_{2i},\qquad i=0,1,\dots
\end{equation}
This is a random walk with independent increments. The sum of two independent uniform variables has a triangular distribution, so the increments have the density $1-|x|$ on $[-1,1]$, which is symmetric.
On the other hand, the first jump is always an ascent, therefore $S_{2i-1}=2i-1-2d_i$. It follows that for $i\ge1$
\[
S_{2i-1}>0\quad\Longleftrightarrow\quad d_i\le i-1\quad\Longleftrightarrow\quad T_i>0,
\]
which is the observation of Tang \cite{Tang}. We ignore the event that $T_i=0$ for some $i\ge1$, which has probability zero. Note that it holds for all $i$ simultaneously. In particular, $N_n$ is the number of positive terms among $T_1,\dots,T_n$.

At this point one can refer to \cite{Feller}. We prefer to recall a simple argument due to Darling \cite{Darling}, to show how the solitaire enters. The idea is to compare the walk with $T_i$ rather than with $T_0$.
Seen from $T_i$, the walk splits into two parts: the terms $T_{i+1}-T_i,\dots,T_n-T_i$, and the terms $T_{i-1}-T_i,\dots,T_0-T_i$ read backwards. These parts are independent, and each of them is a walk with the same distribution of increments. Hence, if $p_n(k)=\PP[N_n=k]$, then
precisely $r$ of the terms $T_0,\dots,T_n$ are bigger than $T_i$ with probability $\sum_k p_i(k)\,p_{n-i}(r-k)$. But the terms are distinct, so for $0\le r\le n$ there is precisely one $i$ with this property, whence
\begin{equation}\label{quad}
\sum_{i=0}^n\sum_{k}p_i(k)\,p_{n-i}(r-k)=1,\qquad 0\le r\le n.
\end{equation}
For $n\ge1$ each of the terms with $i=0$ and $i=n$ is equal to $p_n(r)$, while the other terms only involve $p_1,\dots,p_{n-1}$. Therefore the equations determine all $p_n(r)$ recursively. Darling solved them using generating functions, but
it is also easy to check directly that $p_n(k)=u_ku_{n-k}$ is a solution. For this choice the left-hand side of (\ref{quad}) is the sum of $u_ku_{i-k}u_{r-k}u_{n-i-r+k}$ over all $i$ and $k$ with nonnegative indices.
Setting $l=i-k$ we factor the sum as
\[
\Big(\sum_{k=0}^{r}u_k\,u_{r-k}\Big)\Big(\sum_{l=0}^{n-r}u_l\,u_{n-r-l}\Big)=1
\]
by the identity (\ref{conv}) obtained from the solitaire. This proves Theorem~\ref{thm:tang}. As in \cite{Darling}, the argument applies to any random walk with independent increments which have the same symmetric and continuous distribution.

In terms of the counts, the result says that $N_n=k$ for
\begin{equation}\label{count}
\binom{2n}{2k}\,\big((2k-1)!!\,(2n-2k-1)!!\big)^2
\end{equation}
permutations of $2n$ cards. For $k=0$ and $k=n$ this is $((2n-1)!!)^2$, as was shown in \cite{BDN}.

The analogy with the solitaire becomes closer if instead of $N_n$ we look at the maximum. We call $i\ge1$ a \emph{ladder time} if $T_i>T_j$ for all $j<i$, that is if the walk reaches a new maximum at time $i$. This means that the walk seen backwards from $T_i$ is negative, which has probability $p_i(0)=u_i$.
If $i$ is a ladder time, a later time $j$ is a ladder time when $T_j$ exceeds $T_i$ and the terms between them, and this only depends on the increments after $i$. Arguing as in Section~\ref{sec:low} we arrive at the following conclusion.

\begin{theorem}\label{thm:rec}
Let $R$ be the set of ladder times of the random walk $T_0,\dots,T_n$. Then $\{2i:i\in R\}$ has the same distribution as the set of times when the table is empty. In particular, the maximum of the walk is at $T_i$ with probability $u_iu_{n-i}$.
\end{theorem}

For random walks this is well known, see \cite[Corollary 1]{Darling} for the position of the maximum and \cite[Chapter XII]{Feller} for the ladder times. By Theorem~\ref{thm:high}, the number of ladder times has the same distribution as $K$. We state Theorem~\ref{thm:rec} here because the comparison of any $T_i$ and $T_j$ can also be made in terms of the permutation. Indeed, $T_j>T_i$ for $j>i$ means that going from $U_{2i}$ to $U_{2j}$
the particle makes less than $j-i$ full turns, and the number of full turns only depends on the cyclic order of the points $U_0,\dots,U_{2n}$. We shall use this in the next section.

\section{The bijection}\label{sec:bij}

In this section the uniform variables are replaced by a permutation $a_1,\dots,a_{2n}$ of $[2n]$, and we set $a_0=0$. The circle now has $2n+1$ places $0,1,\dots,2n$, where $2n$ is followed by $0$, and all operations with places are modulo $2n+1$. The particle jumps from $a_0$ to $a_1$, then to $a_2$ and so on, visiting every place once.
The jump from $a_{j-1}$ to $a_j$ covers $a_j-a_{j-1}$ places in the case of ascent, and $a_j-a_{j-1}+2n+1$ places in the case of descent. Taking the whole circle as the unit of length, we have as in (\ref{T})
\[
T_i=i-d_i-\frac{a_{2i}}{2n+1},\qquad i=0,1,\dots,n.
\]
For instance, for $3\,1\,2\,4$ the values $T_0,T_1,T_2$ are $0,-\frac15,\frac15$. As before, $N_n$ is the number of positive terms, and the order of the terms only depends on the cyclic order of $a_0,\dots,a_{2n}$.

\subsection*{From $N_n$ to the maximum}

For a random walk the number of positive terms and the position of the maximum are related by a rearrangement of increments, which goes back to Sparre Andersen. One takes the increments with $T_i>0$ in the decreasing order of $i$, and after them the increments with $T_i\le0$ in the
increasing order, see \cite[Section XII.8]{Feller}. If we rearrange in this way the pairs of jumps on our circle, some points may coincide and the result is not a permutation. The remedy is to characterise a jump not by its length but by the number of points passed.

Let $g_j\in\{0,\dots,j-1\}$ be the number of points among $a_0,\dots,a_{j-1}$, which the particle passes in the jump from $a_{j-1}$ to $a_j$. Given the cyclic order of $a_0,\dots,a_{j-1}$, the digit $g_j$ determines the position of $a_j$ among these points. Thus $g_1,\dots,g_{2n}$ are also product coordinates for the permutation.

We define a mapping $\Phi$ of the set of permutations of $[2n]$ to itself. We start with a single point on the circle, and for $i=1,\dots,n$ we add two points to the sequence as follows.
\begin{itemize}
\item[(a)] If $T_i<0$, the two points are added at the end. The jump from the last point to the first new point passes $g_{2i-1}$ points, and the next jump passes $g_{2i}$ points.
\item[(b)] If $T_i>0$, the two points are added in front. The jump from the first new point to the beginning of the sequence passes $g_{2i-1}$ points, and the jump from the second new point to the first new point passes $g_{2i}$ points.
\end{itemize}
In the end, we assign value $0$ to the first point of the sequence, and number the other points as they follow on the circle. The values from the second point on make up the permutation $\Phi(a_1,\dots,a_{2n})$.

\begin{figure}[ht]\centering
\begin{tikzpicture}[font=\small]
\begin{scope}[xshift=0cm]
\draw[gray!60] (0,0)--(90:2.25) node[above,black] {$0$};
\draw[gray!35] (0,0)--(18.0:2.25); \node at (18.0:2.5) {$1$};
\draw[gray!35] (0,0)--(-54.0:2.25); \node at (-54.0:2.5) {$2$};
\draw[gray!35] (0,0)--(-126.0:2.25); \node at (-126.0:2.5) {$3$};
\draw[gray!35] (0,0)--(-198.0:2.25); \node at (-198.0:2.5) {$4$};
\draw[thick] plot coordinates {(90.00:0.750) (84.00:0.760) (78.00:0.771) (72.00:0.781) (66.00:0.791) (60.00:0.802) (54.00:0.812) (48.00:0.822) (42.00:0.833) (36.00:0.843) (30.00:0.853) (24.00:0.864) (18.00:0.874) (12.00:0.884) (6.00:0.895) (0.00:0.905) (-6.00:0.915) (-12.00:0.926) (-18.00:0.936) (-24.00:0.946) (-30.00:0.957) (-36.00:0.967) (-42.00:0.977) (-48.00:0.988) (-54.00:0.998) (-60.00:1.008) (-66.00:1.019) (-72.00:1.029) (-78.00:1.039) (-84.00:1.050) (-90.00:1.060) (-96.00:1.070) (-102.00:1.081) (-108.00:1.091) (-114.00:1.101) (-120.00:1.112) (-126.00:1.122)};
\draw[thick,-{Stealth[length=5pt]}] (-15.84:0.932)--(-20.16:0.940);
\draw[thick] plot coordinates {(-126.00:1.122) (-132.00:1.132) (-138.00:1.143) (-144.00:1.153) (-150.00:1.163) (-156.00:1.174) (-162.00:1.184) (-168.00:1.194) (-174.00:1.205) (-180.00:1.215) (-186.00:1.225) (-192.00:1.236) (-198.00:1.246) (-204.00:1.256) (-210.00:1.267) (-216.00:1.277) (-222.00:1.287) (-228.00:1.298) (-234.00:1.308) (-240.00:1.318) (-246.00:1.329) (-252.00:1.339) (-258.00:1.349) (-264.00:1.360) (-270.00:1.370) (-276.00:1.380) (-282.00:1.391) (-288.00:1.401) (-294.00:1.411) (-300.00:1.422) (-306.00:1.432) (-312.00:1.442) (-318.00:1.453) (-324.00:1.463) (-330.00:1.473) (-336.00:1.484) (-342.00:1.494)};
\draw[thick,-{Stealth[length=5pt]}] (-231.84:1.304)--(-236.16:1.312);
\draw[thick] plot coordinates {(-342.00:1.494) (-348.55:1.505) (-355.09:1.517) (-361.64:1.528) (-368.18:1.539) (-374.73:1.550) (-381.27:1.562) (-387.82:1.573) (-394.36:1.584) (-400.91:1.595) (-407.45:1.607) (-414.00:1.618)};
\draw[thick,-{Stealth[length=5pt]}] (-375.84:1.552)--(-380.16:1.560);
\draw[thick] plot coordinates {(-414.00:1.618) (-420.26:1.629) (-426.52:1.640) (-432.78:1.650) (-439.04:1.661) (-445.30:1.672) (-451.57:1.683) (-457.83:1.693) (-464.09:1.704) (-470.35:1.715) (-476.61:1.726) (-482.87:1.737) (-489.13:1.747) (-495.39:1.758) (-501.65:1.769) (-507.91:1.780) (-514.17:1.791) (-520.43:1.801) (-526.70:1.812) (-532.96:1.823) (-539.22:1.834) (-545.48:1.844) (-551.74:1.855) (-558.00:1.866)};
\draw[thick,-{Stealth[length=5pt]}] (-483.84:1.738)--(-488.16:1.746);
\fill (90.00:0.750) circle (2.6pt);
\filldraw[fill=white,thick] (-126.00:1.122) circle (2.4pt);
\fill (-342.00:1.494) circle (2.6pt);
\filldraw[fill=white,thick] (-414.00:1.618) circle (2.4pt);
\fill (-558.00:1.866) circle (2.6pt);
\end{scope}
\begin{scope}[xshift=7cm]
\draw[gray!60] (0,0)--(90:2.25) node[above,black] {$0$};
\draw[gray!35] (0,0)--(18.0:2.25); \node at (18.0:2.5) {$1$};
\draw[gray!35] (0,0)--(-54.0:2.25); \node at (-54.0:2.5) {$2$};
\draw[gray!35] (0,0)--(-126.0:2.25); \node at (-126.0:2.5) {$3$};
\draw[gray!35] (0,0)--(-198.0:2.25); \node at (-198.0:2.5) {$4$};
\draw[thick] plot coordinates {(90.00:0.750) (84.00:0.760) (78.00:0.771) (72.00:0.781) (66.00:0.791) (60.00:0.802) (54.00:0.812) (48.00:0.822) (42.00:0.833) (36.00:0.843) (30.00:0.853) (24.00:0.864) (18.00:0.874) (12.00:0.884) (6.00:0.895) (0.00:0.905) (-6.00:0.915) (-12.00:0.926) (-18.00:0.936) (-24.00:0.946) (-30.00:0.957) (-36.00:0.967) (-42.00:0.977) (-48.00:0.988) (-54.00:0.998)};
\draw[thick,-{Stealth[length=5pt]}] (20.16:0.870)--(15.84:0.878);
\draw[thick] plot coordinates {(-54.00:0.998) (-60.00:1.008) (-66.00:1.019) (-72.00:1.029) (-78.00:1.039) (-84.00:1.050) (-90.00:1.060) (-96.00:1.070) (-102.00:1.081) (-108.00:1.091) (-114.00:1.101) (-120.00:1.112) (-126.00:1.122)};
\draw[thick,-{Stealth[length=5pt]}] (-87.84:1.056)--(-92.16:1.064);
\draw[thick] plot coordinates {(-126.00:1.122) (-132.00:1.132) (-138.00:1.143) (-144.00:1.153) (-150.00:1.163) (-156.00:1.174) (-162.00:1.184) (-168.00:1.194) (-174.00:1.205) (-180.00:1.215) (-186.00:1.225) (-192.00:1.236) (-198.00:1.246) (-204.00:1.256) (-210.00:1.267) (-216.00:1.277) (-222.00:1.287) (-228.00:1.298) (-234.00:1.308) (-240.00:1.318) (-246.00:1.329) (-252.00:1.339) (-258.00:1.349) (-264.00:1.360) (-270.00:1.370) (-276.00:1.380) (-282.00:1.391) (-288.00:1.401) (-294.00:1.411) (-300.00:1.422) (-306.00:1.432) (-312.00:1.442) (-318.00:1.453) (-324.00:1.463) (-330.00:1.473) (-336.00:1.484) (-342.00:1.494)};
\draw[thick,-{Stealth[length=5pt]}] (-231.84:1.304)--(-236.16:1.312);
\draw[thick] plot coordinates {(-342.00:1.494) (-348.00:1.504) (-354.00:1.515) (-360.00:1.525) (-366.00:1.535) (-372.00:1.546) (-378.00:1.556) (-384.00:1.566) (-390.00:1.577) (-396.00:1.587) (-402.00:1.597) (-408.00:1.608) (-414.00:1.618) (-420.00:1.628) (-426.00:1.639) (-432.00:1.649) (-438.00:1.659) (-444.00:1.670) (-450.00:1.680) (-456.00:1.690) (-462.00:1.701) (-468.00:1.711) (-474.00:1.721) (-480.00:1.732) (-486.00:1.742) (-492.00:1.752) (-498.00:1.763) (-504.00:1.773) (-510.00:1.783) (-516.00:1.794) (-522.00:1.804) (-528.00:1.814) (-534.00:1.825) (-540.00:1.835) (-546.00:1.845) (-552.00:1.856) (-558.00:1.866)};
\draw[thick,-{Stealth[length=5pt]}] (-447.84:1.676)--(-452.16:1.684);
\fill (90.00:0.750) circle (2.6pt);
\filldraw[fill=white,thick] (-54.00:0.998) circle (2.4pt);
\fill (-126.00:1.122) circle (2.6pt);
\filldraw[fill=white,thick] (-342.00:1.494) circle (2.4pt);
\fill (-558.00:1.866) circle (2.6pt);
\end{scope}
\end{tikzpicture}
\caption{The particle for the permutation $3\,1\,2\,4$ (left) and for its image $2\,3\,1\,4$ under $\Phi$ (right). It moves on a circle with places $0,\dots,4$. To avoid overlaps the path is drawn as a spiral, so only the direction from the centre matters. Black points are the positions at even times. Each passage through $0$ is a descent. The whole distance is the same, one full turn and $\frac45$ of the circle.}
\label{fig:spiral}
\end{figure}
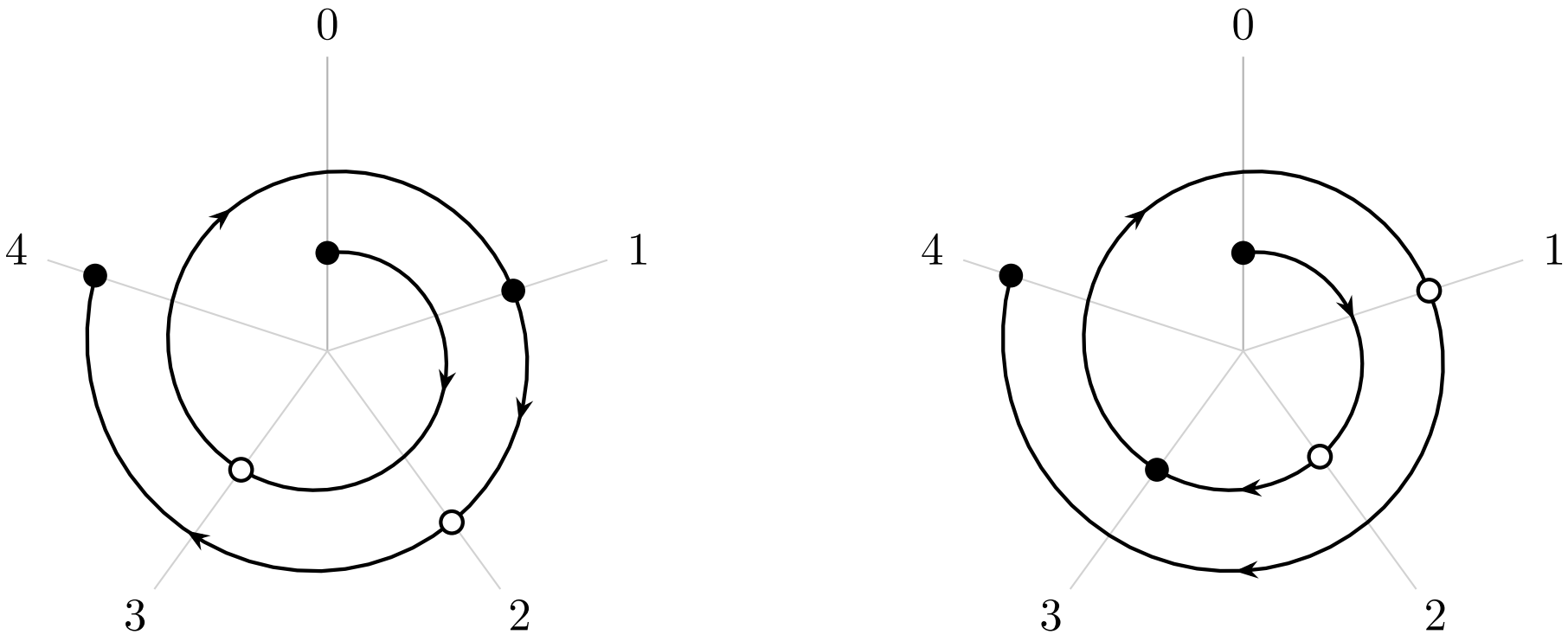

For example, for $3\,1\,2\,4$ we have $g_1,\dots,g_4$ equal to $0,1,0,1$, and $T_1<0<T_2$. After the first step the sequence is $0\,2\,1$. In the second step two points are added in front, and the result is $0\,2\,3\,1\,4$, that is the permutation $2\,3\,1\,4$. Here $N_2=1$, and for the new permutation $T_0,T_1,T_2$ are $0,\frac25,\frac15$, with the maximum at $T_1$, see Figure~\ref{fig:spiral}.

To see what is preserved by this construction, we consider any sequence of distinct points $x_0,\dots,x_{2m}$ on the circle. Let $d$ be the number of full turns in the course of the jumps from $x_0$ to $x_{2m}$, and let $s$ be the number of points among $x_1,\dots,x_{2m}$ on the arc from $x_0$ to $x_{2m}$, including the endpoint $x_{2m}$. For the sequence $a_0,\dots,a_{2m}$ these are the number of descents $d_m$ and the initial rank of $a_{2m}$, that is its rank among $a_1,\dots,a_{2m}$. For $m=n$ the initial rank is $a_{2n}$ itself. By the partial sum at $x_{2i}$ we mean, as in (\ref{T}), the number $i$ minus the distance covered from $x_0$ to $x_{2i}$. For equally spaced points the whole distance is $d+s/(2m+1)$, so the last partial sum is $m-d-s/(2m+1)$.

\begin{lemma}\label{lem:ends}
Suppose we add two points to $x_0,\dots,x_{2m}$ either at the end as in {\rm (a)}, or in front as in {\rm (b)}, with the same numbers $g$ and $h$ of points passed by the two jumps. Then
\begin{itemize}
\item[{\rm (i)}] the number of full turns is the same in both cases,
\item[{\rm (ii)}] the number of points on the arc from the first to the last point is the same in both cases,
\item[{\rm (iii)}] in each case, the order of the partial sums at $x_0,x_2,\dots,x_{2m}$ is the same as before the points were added.
\end{itemize}
The numbers in {\rm (i)} and {\rm (ii)} depend on $x_0,\dots,x_{2m}$ only through $d$ and $s$.
\end{lemma}

\begin{proof}
We begin with (iii). For $i<j$ let $D$ be the distance covered by the particle on the way from $x_{2i}$ to $x_{2j}$. The partial sum at $x_{2j}$ is bigger than the one at $x_{2i}$ if and only if $D<j-i$. Since $x_{2i}$ and $x_{2j}$ are different points, $D$ is not an integer, therefore the condition means that the integer part of $D$ is less than $j-i$.
The integer part is the number of times the particle returns to the position $x_{2i}$ on this way. Every jump is shorter than the full circle, and no jump ends at $x_{2i}$, therefore this is the number of jumps which pass the point $x_{2i}$. The latter is determined by the cyclic order of $x_{2i},x_{2i+1},\dots,x_{2j}$, and does not depend on the distances between the points. Adding new points, at the end or in front, changes neither the cyclic order of the old points nor the jumps between them. If the points are added in front, the indices of all old
sums increase by one, but the difference $j-i$ is the same.

Now we prove (i) and (ii). We add the points $y,z$ at the end, and let the $2m+3$ points be equally spaced. We consider the reflection $\rho$ of the circle which exchanges $x_0$ and $x_{2m}$ (for $m=0$, which fixes $x_0$). It maps the arc from $x_0$ to $x_{2m}$ onto itself, and maps the complementary arc onto itself. Since $\rho$ reverses the direction, a jump from $u$ to $v$ corresponds to a jump from $\rho(v)$ to $\rho(u)$ of the same length, which passes the same number of points.
Thus the jumps from $x_{2m}$ to $y$ and from $y$ to $z$ correspond to the jumps from $\rho(y)$ to $x_0$ and from $\rho(z)$ to $\rho(y)$. Each of the two arcs contains as many points of the sequence $x_0,\dots,x_{2m}$ as before the reflection, hence $\rho(y)$ and $\rho(z)$ are in the places prescribed by (b).
In both cases the distance covered is the sum of $d$, the length of the arc from $x_0$ to $x_{2m}$, and the lengths of two jumps, so the distance is the same. The integer part of this distance is the number of full turns, and the fractional part multiplied by $2m+3$ is the number of points on the arc from the first to the last point.

For the last claim note that only the position of $x_0$ and $x_{2m}$ among the points was used, and this is determined by $s$.
\end{proof}

\begin{theorem}\label{thm:phi}
The mapping $\Phi$ is a bijection, which preserves the number of descents $d_n$ and the last card $a_{2n}$, and takes $N_n$ to the position of the maximum among $T_0,\dots,T_n$.
\end{theorem}

\begin{proof}
We show by induction on $i$ that the sequence obtained after $i$ steps has the same numbers $d$ and $s$ as $a_0,\dots,a_{2i}$, and that the maximum of its partial sums is in position $N_i$. For $i=0$ this is trivial. Suppose this is true for $i-1$. The sequence $a_0,\dots,a_{2i}$ is obtained from $a_0,\dots,a_{2i-2}$ by adding two points at the end with $g=g_{2i-1}$, $h=g_{2i}$. By Lemma~\ref{lem:ends}, in both cases (a) and (b) the new sequence
has the same $d$ and $s$ as $a_0,\dots,a_{2i}$. In particular, the difference of its last and first partial sums has the same sign as $T_i$.

If $T_i<0$, the new last sum is smaller than the first one, hence is not the maximum. By (iii) the position of the maximum does not change, and is $N_{i-1}=N_i$. If $T_i>0$, the new first sum is smaller than the last one, hence is not the maximum. The positions of the other sums are shifted by one, and by (iii) the position of the maximum is $N_{i-1}+1=N_i$.

For $i=n$ we obtain the claims on $d_n$, $a_{2n}$ and $N_n$. To show that $\Phi$ is a bijection, we recover $a_1,\dots,a_{2n}$ from the final sequence. The sign of $T_n$ is known, because $T_n$ is determined by $d_n$ and $a_{2n}$, and shows where the last two points were added. Removing them we find $g_{2n-1}$, $g_{2n}$ and the sequence after $n-1$ steps. This sequence has the same $d$ and $s$ as $a_0,\dots,a_{2n-2}$, so the sign of $T_{n-1}$ is also known, and we may continue, and find all $g_1,\dots,g_{2n}$, which determine the permutation.
\end{proof}

It follows that $N_n$ and the position of the maximum have the same distribution for any random permutation of $[2n]$, whose distribution depends only on the number of descents, in particular for the $D$-arrangements studied in \cite{GO2}.

\subsection*{Splitting at the maximum}

Suppose $T_i$ is the maximum. We subtract $a_{2i}$ from $a_0,\dots,a_{2n}$ modulo $2n+1$, and read the new values from $0$ to the left and to the right. We obtain two sequences of $2i$ and $2n-2i$ cards, which together contain $1,\dots,2n$. The first is read backwards, and every jump of length $V$
becomes a jump of length $1-V$, so the increments $1-V_{2j-1}-V_{2j}$ change the sign. Thus for both sequences the values $T_j$, $j\ge 1$, are negative. Conversely, a choice of $2i$ values for the left part, together with two permutations with this property, determine $a_1,\dots,a_{2n}$, because $a_0=0$ allows us to recover the constant.

The solitaire has a similar structure. If $2i$ is the last time the table is empty, the deck is comprised of a game won with $2i$ cards, followed by a game with $2n-2i$ cards where the table is never empty after the first card is dealt. In view of Lemma~\ref{lem:won} it remains to match the two kinds of
permutations of $[2m]$: those with negative $T_1,\dots,T_m$, and the games won.

\subsection*{Negative walks and games won}

The values $T_1,\dots,T_m$ are negative if and only if in each prefix of the permutation there are no more ascents than descents. Such permutations of $[2m]$ appear in \cite{BDN} as a special case of labelled paths. By \cite[Theorem 12]{BDN}, applied to paths without
horizontal steps, they are in bijection with perfect matchings of $[4m]$, which have no pair connecting $\{1,\dots,2m\}$ and $\{2m+1,\dots,4m-1\}$.
Then, for reasons of parity, $4m$ is not matched with an element of the first set either, and we have an ordered pair of matchings of $2m$ points.

The games won are also encoded by pairs of matchings. By Section~\ref{sec:low}, for these games both $c_j$ and $e_j$ assume arbitrary values in the range $\{1,\dots,2j-1\}$. The digits $e_m,\dots,e_1$ define a matching of $[2m]$: the lowest point is matched with the $e_m$th of the
other points, then the lowest of the remaining points is matched with the $e_{m-1}$th of the others, and so on. This is just the set of couples of the game. The digits $c_m,\dots,c_1$ define the second matching by the same rule. In \cite[Theorem 1]{GK02} these digits appeared as a rigging of the first matching.

Thus a pair of matchings connects a permutation with negative $T_1,\dots,T_m$ to a game won. This completes the proof of Theorem~\ref{thm:bij}.

\subsection*{Example}

For the deck $6\,2\,4\,8\,3\,7\,5\,1$ we have $T_1,\dots,T_4$ equal to $-\frac29,\frac19,\frac29,-\frac19$, so $N_4=2$. The successive images under $\Phi$ of the first $2,4,6$ and $8$ cards, replaced by their ranks among these cards, are
\[
2\,1,\qquad 2\,3\,1\,4,\qquad 3\,6\,2\,4\,1\,5,\qquad 4\,8\,3\,6\,2\,7\,5\,1.
\]
For the last permutation $T_1,\dots,T_4$ are $\frac19,\frac39,\frac29,-\frac19$ with the maximum at $T_2$. Subtracting the fourth card $6$ modulo $9$ we obtain $3\,7\,2\,6\,0\,5\,1\,8\,4$, which splits into $6\,2\,7\,3$ and $5\,1\,8\,4$. Both are ordered as $3\,1\,4\,2$, which corresponds to the same matching
$\{1,3\},\{2,4\}$ taken twice. This means that $(c_2,e_2)=(2,2)$ and $(c_1,e_1)=(1,1)$, which gives the deck $2\,1\,3\,4$. By Lemma~\ref{lem:won} this deck becomes $4\,1\,3\,2$. Returning the values, we arrive at
\[
3\,2\,6\,7\;|\;8\,1\,5\,4.
\]
The last time the table is empty is $4=2N_4$.

\subsection*{All ladder times}

\begin{theorem}\label{thm:all}
There is a bijection of the set of permutations of $[2n]$ onto itself, which takes the set $\{2i:i\in R\}$ for the ladder times of $T_0,\dots,T_n$ to the set of times when the table is empty. Its composition with $\Phi$ takes $2N_n$ to the last time the table is empty.
\end{theorem}

\begin{proof}
Let $\beta_m$ be the bijection constructed above, which takes the permutations of $[2m]$ with negative $T_1,\dots,T_m$ to the decks for which the table is never empty after the first card is dealt. First we construct a bijection $\gamma_m$, which takes the permutations with $T_1,\dots,T_{m-1}<0<T_m$ to the decks for which the table is empty at time $2m$ for the first time.

Let $A$ be the set of permutations of $[2m]$ with $T_1,\dots,T_{m-1}<0$, and let $B$ be the set of decks with the table not empty at times $2,\dots,2m-2$. We write $A=A_-\cup A_+$ according to the sign of $T_m$, and $B=B_-\cup B_+$, where $B_+$ is the set of decks with the table empty at time $2m$. Whether a permutation belongs to $A$, or to $B$, only depends on the relative ranking of the first $2m-2$ cards.
Therefore $\beta_{m-1}$, applied to these cards while the last two are kept, defines a bijection $\alpha$ of $A$ onto $B$. On the other hand, $\beta_m$ is a bijection of $A_-$ onto $B_-$. For $x_0\in A_+$ consider the chain
\[
x_0,\quad y_0=\alpha(x_0),\quad x_1=\beta_m^{-1}(y_0),\quad y_1=\alpha(x_1),\quad x_2=\beta_m^{-1}(y_1),\quad\dots
\]
which stops as soon as some $y_l$ is in $B_+$. All $x_l$ are distinct. Indeed, $x_0\in A_+$ is different from $x_1,x_2,\ldots\in A_-$, and if $x_k=x_l$ for $1\le k<l$ then $x_{k-1}=x_{l-1}$, because $\alpha$ and $\beta_m$ are bijections, which leads to $x_0=x_{l-k}$, a contradiction. Since $A$ is finite, the chain stops, and we set $\gamma_m(x_0)=y_l$.
Starting with $y_l\in B_+$ and applying $\alpha^{-1}$ and $\beta_m$ in turn, we pass the same chain backwards until the first element of $A_+$, which is $x_0$. Hence $\gamma_m$ is a bijection of $A_+$ onto $B_+$. This is an instance of the principle of Garsia and Milne \cite{GM}.

Now we split the sequence $a_0,\dots,a_{2n}$ at $a_{2i}$ in two segments, $a_0,\dots,a_{2i}$ and $a_{2i},\dots,a_{2n}$. As was seen above, the permutation is determined by the cyclic order of points in each segment and by the choice of $2i$ values for $a_0,\dots,a_{2i-1}$ after $a_{2i}$ was subtracted. All combinations are possible, and the comparison of partial sums within a segment only depends on the cyclic order of its points.
Similarly, a deck which has the table empty at time $2i$ is determined by the relative rankings of the first $2i$ and the last $2n-2i$ cards, and by the choice of $2i$ values for the first part.

The bijection is defined by induction on $n$. Let $R$ be the set of ladder times.
If $R$ is empty we apply $\beta_n$. If $R=\{n\}$ we apply $\gamma_n$. Otherwise let $i<n$ be the biggest element of $R$ different from $n$, and split at $a_{2i}$. The first segment has the ladder times $R\cap\{1,\dots,i\}$, and we apply to it the bijection for $2i$ cards, which exists by the induction hypothesis. For the second segment the partial sums, counted from $T_i$, are negative, with the possible exception of the last one, which is positive if and only if $n\in R$.
Accordingly, we apply $\beta_{n-i}$ or $\gamma_{n-i}$. We join the two decks, keeping the choice of values. The table is empty at time $2j$ for $j\in R$, $j\le i$, then it is not empty until time $2n$, and is empty at time $2n$ if and only if $n\in R$. Every step can be inverted, since $i$ is found from the deck in the same way as from $R$.

The second claim follows from Theorem~\ref{thm:phi}, because the maximum of $T_0,\dots,T_n$ is at the last ladder time, or at $T_0$ if there are no ladder times.
\end{proof}

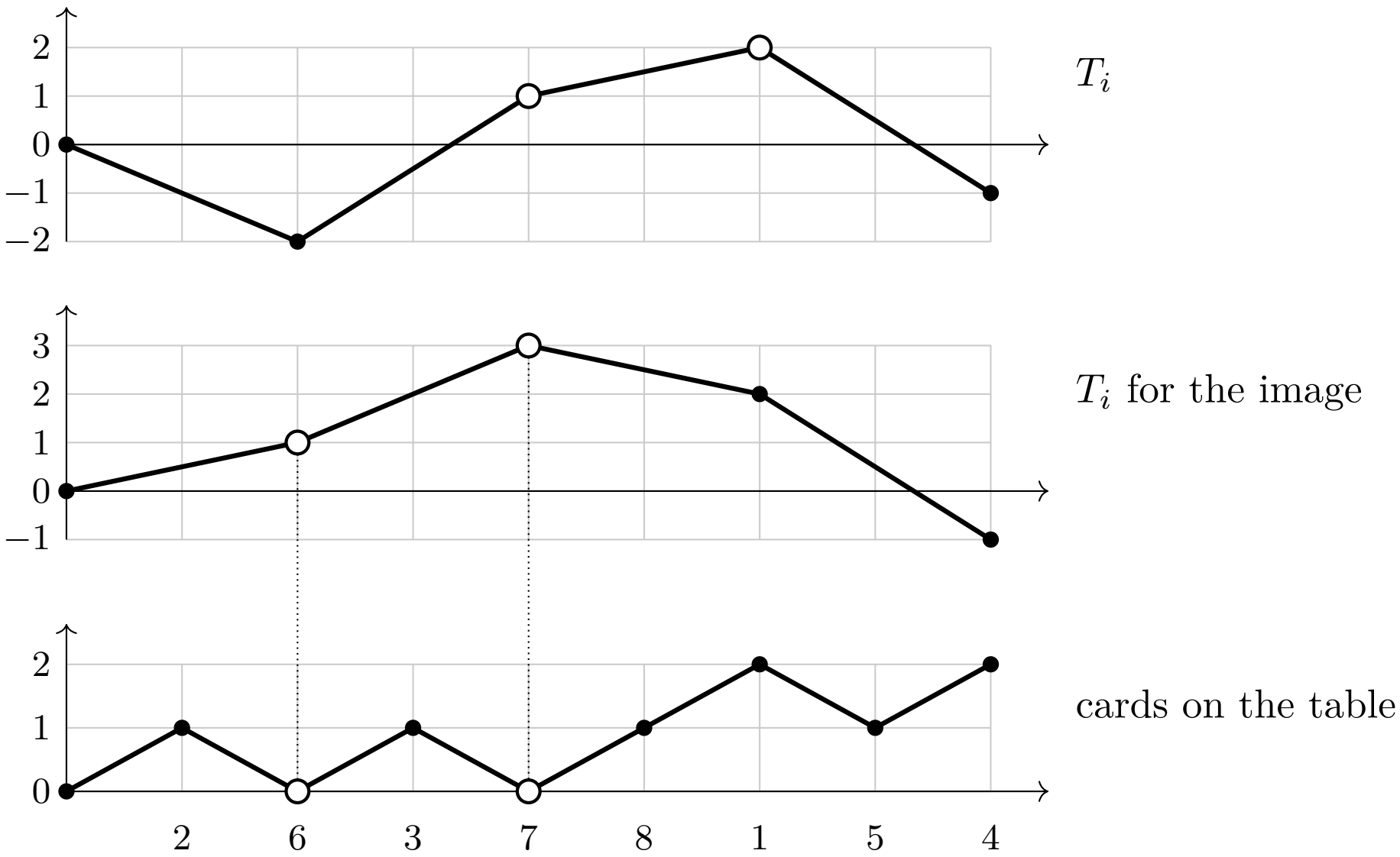
\begin{figure}[ht]\centering
\begin{tikzpicture}[font=\small]
\begin{scope}[yshift=0cm]
\draw[gray!40] (0,-0.84) grid[ystep=0.42,xstep=1] (8,0.84);
\draw[->] (0,0)--(8.5,0); \draw[->] (0,-0.84)--(0,1.19); \node[right] at (8.6,0.604) {$T_i$};
\node[left,font=\footnotesize] at (0,-0.84) {$-2$};
\node[left,font=\footnotesize] at (0,-0.42) {$-1$};
\node[left,font=\footnotesize] at (0,0.0) {$0$};
\node[left,font=\footnotesize] at (0,0.42) {$1$};
\node[left,font=\footnotesize] at (0,0.84) {$2$};
\draw[very thick] (0,0.0)--(2,-0.84)--(4,0.42)--(6,0.84)--(8,-0.42);
\fill (0,0.0) circle (2pt);
\fill (2,-0.84) circle (2pt);
\filldraw[fill=white,thick] (4,0.42) circle (2.8pt);
\filldraw[fill=white,thick] (6,0.84) circle (2.8pt);
\fill (8,-0.42) circle (2pt);
\end{scope}
\begin{scope}[yshift=-3.0cm]
\draw[gray!40] (0,-0.42) grid[ystep=0.42,xstep=1] (8,1.26);
\draw[->] (0,0)--(8.5,0); \draw[->] (0,-0.42)--(0,1.6099999999999999); \node[right] at (8.6,0.856) {$T_i$ for the image};
\node[left,font=\footnotesize] at (0,-0.42) {$-1$};
\node[left,font=\footnotesize] at (0,0.0) {$0$};
\node[left,font=\footnotesize] at (0,0.42) {$1$};
\node[left,font=\footnotesize] at (0,0.84) {$2$};
\node[left,font=\footnotesize] at (0,1.26) {$3$};
\draw[very thick] (0,0.0)--(2,0.42)--(4,1.26)--(6,0.84)--(8,-0.42);
\fill (0,0.0) circle (2pt);
\filldraw[fill=white,thick] (2,0.42) circle (2.8pt);
\filldraw[fill=white,thick] (4,1.26) circle (2.8pt);
\fill (6,0.84) circle (2pt);
\fill (8,-0.42) circle (2pt);
\end{scope}
\begin{scope}[yshift=-5.6cm]
\draw[gray!40] (0,0.0) grid[ystep=0.55,xstep=1] (8,1.1);
\draw[->] (0,0)--(8.5,0); \draw[->] (0,0.0)--(0,1.4500000000000002); \node[right] at (8.6,0.76) {cards on the table};
\node[left,font=\footnotesize] at (0,0.0) {$0$};
\node[left,font=\footnotesize] at (0,0.55) {$1$};
\node[left,font=\footnotesize] at (0,1.1) {$2$};
\draw[very thick] (0,0.0)--(1,0.55)--(2,0.0)--(3,0.55)--(4,0.0)--(5,0.55)--(6,1.1)--(7,0.55)--(8,1.1);
\fill (0,0.0) circle (2pt);
\fill (1,0.55) circle (2pt);
\filldraw[fill=white,thick] (2,0.0) circle (2.8pt);
\fill (3,0.55) circle (2pt);
\filldraw[fill=white,thick] (4,0.0) circle (2.8pt);
\fill (5,0.55) circle (2pt);
\fill (6,1.1) circle (2pt);
\fill (7,0.55) circle (2pt);
\fill (8,1.1) circle (2pt);
\end{scope}
\node[font=\footnotesize] at (1,-6.0) {$2$};
\node[font=\footnotesize] at (2,-6.0) {$6$};
\node[font=\footnotesize] at (3,-6.0) {$3$};
\node[font=\footnotesize] at (4,-6.0) {$7$};
\node[font=\footnotesize] at (5,-6.0) {$8$};
\node[font=\footnotesize] at (6,-6.0) {$1$};
\node[font=\footnotesize] at (7,-6.0) {$5$};
\node[font=\footnotesize] at (8,-6.0) {$4$};
\draw[densely dotted] (2,-2.68)--(2,-5.5);
\draw[densely dotted] (4,-1.84)--(4,-5.5);
\end{tikzpicture}
\caption{Above: the walk $T_0,\dots,T_4$ for the deck $6\,2\,4\,8\,3\,7\,5\,1$, with circles at $N_4=2$ positive terms. In the middle: the walk for the image $4\,8\,3\,6\,2\,7\,5\,1$ under $\Phi$, with circles at the ladder times $1$ and $2$. Below: the game for the deck $2\,6\,3\,7\,8\,1\,5\,4$, which corresponds to the image by Theorem~\ref{thm:all}. The table is empty at times $2$ and $4$, and the last of them is $2N_4$. The heights of the walks are multiplied by $9$, and the time $i$ is drawn at $2i$.}
\label{fig:ladder}
\end{figure}

For example, let the permutation be $4\,8\,3\,6\,2\,7\,5\,1$, with $R=\{1,2\}$. We split at $a_4=6$, and subtract $6$ modulo $9$. The first segment gets the values $3,7,2,6$, and the second $5,1,8,4$. In the first segment we split again at the ladder time $1$, and obtain two decks of two cards, each with the table empty at the end, which make up $2\,6\,3\,7$. To the second segment we apply $\beta_2$, which takes $3\,1\,4\,2$ to $4\,1\,3\,2$, as in the previous example, and obtain $8\,1\,5\,4$. The result is the deck $2\,6\,3\,7\,8\,1\,5\,4$, see Figure~\ref{fig:ladder}.
In the previous example we had $3\,2\,6\,7\,8\,1\,5\,4$, where the last time the table is empty is the same, but the table is not empty at time $2$.

\section{Remarks}

\emph{Random size of the deck.} The arcsine law becomes transparent if the size of the deck is randomised. For $0<t<1$ let the deck have $m$ cards with probability $(1-t)t^m$, $m=0,1,\dots$ Arguing as in the proof of Theorem~\ref{thm:zeros}, we see that
the last time the table is empty and the number of cards dealt after that are independent, and that the former is $2k$ with probability $\sqrt{1-t^2}\;t^{2k}u_k$. For the cycles this agrees with a familiar property: if a random permutation has
geometrically distributed size, the numbers of cycles of different lengths are independent. This device was used by Shepp and Lloyd \cite{SL}, and was called pascalisation in \cite{GS}.

\emph{Noncrossing couples.} We connect by an arc the times at which the two cards of a couple are dealt. 
The arcs do not cross. Indeed, a new card stays on the table only if it is lower than all cards there, so the lowest card is always the last which was put on the table, and it is the first to be removed.
 So if the game with $2n$ cards is won, the couples make up a noncrossing pair partition $w$ of the times $1,\dots,2n$. By Section~\ref{sec:low}, $w$ and the order of the couples by their bottoms are determined by the digits $c_n,\dots,c_1$, and conversely. Hence each $w$ with a possible order has probability $1/(2^n n!)$. An inner couple has a lower bottom than the outer one, so by the hook formula for forests \cite[p.~224]{Stanley} the number of orders is $n!/\prod_a h(a)$, where the product is over the arcs, and $h(a)$ is the number of arcs under $a$, including $a$. Therefore $w$ appears with probability
\[
\prod_{a}\frac1{2h(a)}\,.
\]

Noncrossing partitions with such an order of blocks are known as monotone partitions. The winning probability $u_n$ is the moment of order $2n$ of the continuous arcsine law on $[-1,1]$, and the sum over $w$ is its expansion in monotone cumulants \cite[Theorem 6.1]{HS}. See \cite{Saigo} for a similar counting of pairs in the central limit theorem for monotone independence.

\emph{Concave majorant.} Cycles of permutations also appear in connection with the random walk $T_0,\dots,T_n$ of Section~\ref{sec:walk}. The lengths of faces of its concave majorant are distributed like the cycle lengths of a random permutation of $n$ elements, see \cite[Section 4]{Goldie}, and given the lengths each face has positive slope with probability $\frac12$, independently of the others \cite{APRU}.
Since the faces with positive slope end at the maximum, its position is distributed like the number of elements in the cycles marked by heads, if a fair coin is tossed for each cycle. In Theorem~\ref{thm:cyc} the even cycles of a permutation of $[2n]$ play the role of heads: the halves of their lengths have jointly the same distribution as the lengths of the faces with positive slope. Given the sum $k$ of these numbers, both are distributed by the Ewens formula with parameter $\frac12$.

\emph{Inserting a small step.} The urn in Section~\ref{sec:low} governs the growth of the deck by new lowest cards. The counterpart for random walks is the growth by new smallest steps. Let $T_0,\dots,T_{n-1}$ be the partial sums of a walk with $n-1$ steps, where $T_i\ne0$ for $i\ge1$, and let $j$ be the number of positive terms. We insert a new step, which is much smaller than the others, in one of $n$ places and with one of two signs, all $2n$ possibilities being equally likely. The number of positive terms increases if the step follows a positive term, or if it is the first and has sign plus. These are $2j+1$ possibilities of $2n$, precisely as for the lowest card in the solitaire. Thus if we repeat this with smaller and smaller steps, the number of positive terms follows the Markov--P\'olya urn. The same is true for the position of the maximum.

It is different when the walk of Section~\ref{sec:walk} develops in time. By Theorem~\ref{thm:tang} the distribution of $N_n$ is the same as for the urn, and since $N_n-N_{n-1}$ is $0$ or $1$, this implies for the up-down walk that
\[
\PP[S_{2n-1}>0\mid N_{n-1}=j]=\frac{2j+1}{2n},\qquad 0\le j\le n-1.
\]
But given the whole past the probability is another one, so $N_1,N_2,\dots$ is not the process of the urn.

\section{Open questions}

\emph{Negative walks and games won.} The least transparent step in our bijection is the passage from negative walks to games won, which in \cite{BDN} goes through labelled binary trees. A more direct bijection was also asked for in \cite{BDN}. We can state the question in terms of initial ranks. Let $r_j$ be the rank of $a_j$ among $a_1,\dots,a_j$. There is a descent $a_{j-1}>a_j$ if and only if $r_j\le r_{j-1}$. Therefore the
sequences $r_1,\dots,r_{2m}$ with at least $i$ descents among the first $2i$ terms, for every $i\le m$, are equally many as the sequences of digits $c_j,e_j\in\{1,\dots,2j-1\}$, $j\le m$. Is there a simple transformation of one into the other? The number of permutations with given positions of descents is the dimension function of the graph of zigzag diagrams \cite{GO1}, so this is also a question about paths in that graph.

\emph{The number of cards left.} Theorem~\ref{thm:cyc} is about two variables. Is there a natural companion of $2N_n$ for the up-down walk, which corresponds to the number of cards left on the table? The latter is distributed like the number of odd cycles and is of the order of $\log n$. So the companion cannot 
 be the lowest level reached by the walk, which is of the order of $\sqrt{n}$, and should rather be similar to the number of faces of the concave majorant.

\emph{High cards and the maximum.} By (\ref{returns}) and a well-known property of the simple random walk \cite[Chapter III]{FellerI}, the $k$ highest cards are all tops with the same probability as the walk with $2n-k$ steps reaches level $k$. Is there a direct explanation, where the steps of the walk correspond to the other $2n-k$ cards?

\medskip
\noindent\textbf{Acknowledgement.} Claude (Anthropic) was used in developing some of the proofs, in particular in Sections~\ref{sec:high} and~\ref{sec:bij}, for computer checks and for drafting the text. The author has verified the results and is responsible for the content.

\end{document}